\documentclass[preprint,12pt]{elsarticle}

\usepackage{amssymb}
\usepackage{amsmath}
\usepackage{amsthm}
\usepackage{mathtools}
\usepackage{xcolor}
\usepackage[colorlinks=true,citecolor=blue,linkcolor=blue,urlcolor=blue]{hyperref}
\usepackage{mathscinet}
\DeclareRobustCommand{\conditionD}{\ensuremath{\mathbf{D}}}
\DeclareRobustCommand{\conditionDprime}{\ensuremath{\mathbf{D}^{\boldsymbol{\prime}}}}
\newcommand{\conditionref}[1]{%
    {\hypersetup{linkcolor=black}\textnormal{\bfseries(\ref{#1})}}}
\newtheorem{maintheorem}{Theorem}

\newtheorem{theorem}{Theorem}[section]
\newtheorem{lemma}[theorem]{Lemma}
\newtheorem{proposition}[theorem]{Proposition}
\newtheorem{corollary}[theorem]{Corollary}

\theoremstyle{definition}
\newtheorem{definition}[theorem]{Definition}
\newtheorem{example}[theorem]{Example}

\theoremstyle{remark}
\newtheorem{remark}[theorem]{Remark}

\numberwithin{equation}{section}

\newcommand{\R}{\mathbb{R}}

\newcommand{\Int}[1]{\mathring{#1}}

\newcommand{\e}{\mathrm{e}}

\newcommand{\norm}[1]{\left\lVert #1\right\rVert}
\newcommand{\dd}{\mathrm d}

\DeclareMathOperator{\spanop}{span}
\DeclareMathOperator{\relint}{ri}

\DeclareMathOperator{\Pos}{Pos}

\allowdisplaybreaks

\journal{Journal of Functional Analysis}

\begin{document}
\begin{frontmatter}

\title{Continuity of the cone spectral radius in finite dimensions and on Banach lattices}

\author[snnu]{Yuanyuan Lu}
\ead{yuanyuanlu0313@gmail.com}

\author[snnu]{Lei Zhang\corref{cor1}\fnref{fund1}}
\ead{zhanglei890512@gmail.com}
\cortext[cor1]{Corresponding author.}

\affiliation[snnu]{organization={School of Mathematics and Statistics, Shaanxi Normal University}, city={Xi'an}, postcode={710119}, country={China}}

\begin{abstract}
Lemmens and Nussbaum posed the question of whether every continuous, homogeneous, order-preserving map $f\colon C\to C$ on a finite-dimensional solid closed cone $C$ has a continuous cone spectral radius in their monograph Nonlinear Perron--Frobenius Theory. We answer this question affirmatively by showing that, if continuity failed, successive perturbations would produce an infinite strictly increasing chain of subspaces in the finite-dimensional span of \(C\). Moreover, continuity still holds when an eigenvector lies in the relative interior, provided the cone is normal or the map is compact. Further continuity results are established on Banach lattices and finite product cones.
\end{abstract}


\end{frontmatter}

\section{Introduction}\label{sec:intro}
Throughout this paper, all cones are assumed to be nontrivial. Let $C$ be a closed cone in a real Banach space $X$, and let $f,f_k\colon C\to C$, $k\ge1$, be continuous, compact, (positively) homogeneous, order-preserving maps such that $\lim_{k\to\infty}\norm{f_k-f}_C=0$. A fundamental question is when $f$ has a continuous cone spectral radius, that is, when
\begin{equation}\label{eq:intro-rconv}
    \lim_{k\to\infty}r_C(f_k)=r_C(f)
\end{equation}
holds. Lemmens and Nussbaum~\cite{LN,LNbook} showed that the cone spectral radius is always upper semicontinuous, whereas lower semicontinuity can fail in infinite dimensions even for a compact linear map on a closed total cone. In finite dimensions, continuity was established on $\R_+^n$ by Nussbaum~\cite[Theorem~3.1(2)]{Nussbaum1986} and on polyhedral cones by Lemmens and Nussbaum~\cite[Corollary~4.5]{LN}. In~\cite[Problem~5.5.1]{LNbook} (see also~\cite[Section~5]{LN}), they proposed the following open question:
\begin{itemize}
    \item Does~\eqref{eq:intro-rconv} hold for all continuous, homogeneous, order-preserving maps $f\colon C\to C$ on a finite-dimensional solid closed cone $C$?
\end{itemize}

Lemmens and Nussbaum~\cite{LN} also proved continuity under a spectral gap condition or when $C$ satisfies condition~$\mathsf{G}$ at an eigenvector of $f$ associated with $r_C(f)$.

In this paper, we aim to address the following two problems:
\begin{itemize}
    \item[\textup{(i)}] proving continuity on finite-dimensional closed cones, thereby resolving~\cite[Problem~5.5.1]{LNbook};
    \item[\textup{(ii)}] obtaining sufficient conditions for continuity in infinite dimensions without assuming a spectral gap condition or condition~$\mathsf{G}$.
\end{itemize}

The cone spectrum of $f$ may have no gaps below $r_C(f)$ and $f$ may have no eigenvector in $\Int{C}$, so the sufficient conditions of~\cite{LN} need not be satisfied even in finite dimensions. Our first main result shows that continuity still holds, answering~\cite[Problem~5.5.1]{LNbook} in the affirmative.

\begin{maintheorem}\label{thm:finite-general}
Let $X$ be a finite-dimensional real Banach space and let $C\subseteq X$ be a closed cone. Let $f,f_k\colon C\to C$, $k\ge1$, be continuous, homogeneous, and order-preserving. If $\lim_{k\to \infty} \norm{f_k-f}_C=0$, then $\lim_{k\to\infty}r_C(f_k)=r_C(f)$.
\end{maintheorem}

Lemmens and Nussbaum~\cite[Corollary~4.4]{LN} proved that $f$ has a continuous cone spectral radius whenever an eigenvector associated with $r_C(f)$ lies in $\Int{C}$. We further show that continuity still holds when such an eigenvector lies in the relative interior $\relint C$ (see Definition~\ref{def:relint} and Theorem~\ref{thm:relative}). The proof of Theorem~\ref{thm:finite-general} requires further analysis. We use an iterative perturbation argument. Indeed, if continuity fails, we construct an infinite sequence of maps whose associated eigenvectors lie outside $\relint C$, even though each map arises as a limit of approximating maps with eigenvectors in $\relint C$. Moreover, the dimensions of the associated subspaces increase strictly along the sequence, contradicting the assumption that $X$ is finite-dimensional.

We next turn to general Banach spaces and establish sufficient conditions for the continuity of the cone spectral radius. Replacing $\Int{C}$ with $\relint C$, we extend the interior-eigenvector continuity results for normal cones~\cite[Lemma~2.1]{WangZhangZhao2026} and compact maps~\cite[Corollary~4.4]{LN} to closed cones with possibly empty interior.

\begin{maintheorem}\label{thm:relative}
Let $C$ be a closed cone in a real Banach space $X$, and let $f,f_k\colon C\to C$, $k\ge1$, be continuous, homogeneous, and order-preserving. Suppose that $f(u)=r_C(f)u$ for some $u\in\relint C$ and $\lim_{k\to \infty} \norm{f_k-f}_C=0$. If either of the following conditions holds:
\begin{itemize}
    \item[\textup{(i)}] $C$ is normal;
    \item[\textup{(ii)}] $f$ is compact,
\end{itemize}
then $\lim_{k\to\infty}r_C(f_k)=r_C(f)$.
\end{maintheorem}

Although $C$ still satisfies condition~$\mathsf{G}$ at every point of $\relint C$, the positive cone of an infinite-dimensional Banach lattice may have empty relative interior. A natural attempt is to replace points in $\relint C$ with quasi-interior points (see Definition~\ref{def:quasi-interior}). However, $\ell^1_+$ does not satisfy condition~$\mathsf{G}$ at any quasi-interior point, and Example~\ref{ex:compact-nonsupport} shows that~\eqref{eq:intro-rconv} can still fail even for compact nonsupporting maps (see Definition~\ref{def:nonsupporting}). An additional assumption is therefore needed to ensure continuity of the cone spectral radius. We introduce the following condition on $f\colon C\to C$:
\begingroup
\renewcommand{\labelenumi}{\textnormal{\bfseries(\theenumi)}}
\begin{enumerate}
    \renewcommand{\theenumi}{\conditionD}
    \item\label{eq:compact-increment} If $f(u)\le\lambda u$ for some quasi-interior point $u\in C$ and $\lambda\ge0$, then $r_C(f)\le\lambda$.
\end{enumerate}
\endgroup

In particular, condition~\conditionref{eq:compact-increment} is automatically satisfied when $u\in\Int{C}$ (see~\cite[Theorem~2.2]{MPN2002}). Under condition~\conditionref{eq:compact-increment}, we obtain the following continuity result on Banach lattices.

\begin{maintheorem}\label{thm:compact-qi}
Let $X$ be a real Banach lattice with positive cone $C$, and let $f\colon C\to C$ be a continuous, compact, homogeneous, and order-preserving map satisfying condition~\conditionref{eq:compact-increment}. Assume that for each $\lambda\in\sigma_C(f)\cap(0,\infty)$, there exists a quasi-interior point $u\in C$ such that $f(u)=\lambda u$. Then $f$ has a continuous cone spectral radius.
\end{maintheorem}

In particular, Theorem~\ref{thm:compact-qi} holds whenever $f$ is semi-nonsupporting and satisfies condition~\conditionref{eq:compact-increment} (see Definition~\ref{def:nonsupporting} and Corollary~\ref{cor:compact-seminonsupport}), as well as for maps associated with mating functions commonly used in two-sex population models (see Example~\ref{ex:pairing-increment}). On a finite product cone $C=C_1\times\cdots\times C_m$, a further difficulty arises because eigenvectors may have zero components and hence fail to be quasi-interior points of $C$. To handle such eigenvectors, we restrict $f$ to invariant subcones. Since condition~\conditionref{eq:compact-increment} is not automatically inherited by these restrictions, we strengthen it to the following condition on $f\colon C\to C$:
\begingroup
\renewcommand{\labelenumi}{\textnormal{\bfseries(\theenumi)}}
\begin{enumerate}
    \renewcommand{\theenumi}{\conditionDprime}
    \item\label{eq:compact-increment-prime} There exists a continuous, compact, homogeneous map $H\colon C\to C$ such that $f(x+y)\le f(x)+H(y)$ for all $x,y\in C$.
\end{enumerate}
\endgroup

Indeed, condition~\conditionref{eq:compact-increment-prime} implies condition~\conditionref{eq:compact-increment} (see Lemma~\ref{lem:quasi-super}) and holds automatically for compact subadditive maps (see Corollary~\ref{cor:compact-subadditive}). Under this condition, we establish the following continuity result on finite product cones.

\begin{maintheorem}\label{thm:zero-components}
Let $X_1,\ldots,X_m$ be real Banach lattices with positive cones $C_1,\ldots,C_m$, respectively, and set $X=X_1\times\cdots\times X_m$ and $C=C_1\times\cdots\times C_m$. Let $f\colon C\to C$ be a continuous, compact, homogeneous, and order-preserving map satisfying condition~\conditionref{eq:compact-increment-prime}. Suppose that for each $\lambda\in\sigma_C(f)\cap(0,\infty)$ there exists $u=(u_1,\ldots,u_m)\in C\setminus\{0\}$ with $f(u)=\lambda u$ such that each nonzero component $u_i$ is a quasi-interior point of $C_i$. Then $f$ has a continuous cone spectral radius.
\end{maintheorem}

\begin{remark}
If $u_i\in\{0\}\cup\relint C_i$ for all $i=1,\ldots,m$, Theorem~\ref{thm:zero-components} remains valid without condition~\conditionref{eq:compact-increment-prime} (see Proposition~\ref{prop:zero-components:relative}).
\end{remark}

Under the assumptions of Theorem~\ref{thm:zero-components}, condition~\conditionref{eq:compact-increment-prime} remains valid on the invariant subcones determined by the nonzero components of eigenvectors, ensuring that $f$ has only finitely many positive eigenvalues. As an application, we consider a variant of the mosquito model of Wang, Zhang, and Zhao~\cite{WangZhangZhao2026} with sex-dependent diffusion and mortality rates. Using Theorem~\ref{thm:zero-components}, we establish continuity of its basic reproduction ratio, defined as the cone spectral radius of the associated next-generation operator (see Example~\ref{ex:mosquito-next-generation}).

Before closing this section, we briefly summarize how our results address problems~\textup{(i)} and~\textup{(ii)}:
\begin{itemize}
    \item[\textup{(i)}] Theorem~\ref{thm:finite-general} answers~\cite[Problem~5.5.1]{LNbook} in the affirmative for every finite-dimensional closed cone $C$, without requiring $C$ to be solid or polyhedral, thereby generalizing~\cite[Corollary~4.5]{LN} to cones such as $\Pos_n(\R)$. Moreover, the proof relies on an iterative perturbation argument rather than spectral gap conditions or interior eigenvectors.
    \item[\textup{(ii)}] Theorem~\ref{thm:relative} extends~\cite[Corollary~4.4]{LN} from $\Int{C}$ to $\relint C$. However, when $\relint C=\varnothing$, Example~\ref{ex:compact-nonsupport} shows that even a compact nonsupporting map on $\ell^1_+$ may fail to have a continuous cone spectral radius. To overcome this difficulty, we introduce conditions~\conditionref{eq:compact-increment} and~\conditionref{eq:compact-increment-prime}, under which Theorems~\ref{thm:compact-qi} and~\ref{thm:zero-components} establish continuity without a spectral gap condition or condition~$\mathsf{G}$, with Theorem~\ref{thm:zero-components} further handling eigenvectors with zero components on finite product cones. Furthermore, these conditions hold not only for compact subadditive maps but also for non-subadditive homogeneous operators arising in two-sex population models.
\end{itemize}

This paper is organized as follows. In the next section, we recall basic definitions and auxiliary spectral results. In Section~\ref{sec:relative}, we prove Theorem~\ref{thm:relative} for maps admitting an eigenvector in the relative interior of the cone. In Section~\ref{sec:finite-general}, we establish continuity of the cone spectral radius in finite dimensions and apply the result to the positive semidefinite cone. In Section~\ref{sec:compact}, we study continuity on Banach lattices and finite product cones. The paper ends with examples illustrating conditions~\conditionref{eq:compact-increment} and~\conditionref{eq:compact-increment-prime} and an application to a mosquito model in Section~\ref{sec:examples}.

\section{Preliminaries and auxiliary results}\label{sec:prelim}

In this section, we recall the definitions and auxiliary results used throughout the paper. Let $(E,\norm{\cdot})$ be a real Banach space equipped with a closed cone $E_+\subseteq E$, and denote by $\le$, $<$, and $\ll$ the partial, strict, and strong orders on $E$ induced by $E_+$, respectively. Recall from~\cite[Section~2]{LN} that a nonempty closed convex subset $E_+\subseteq E$ is a closed cone if $tE_+\subseteq E_+$ for all $t\ge0$ and $E_+\cap(-E_+)=\{0\}$, it is solid when $\Int{E}_+\ne\varnothing$, and normal if there exists $M>0$ such that $0\le x\le y$ implies $\norm{x}\le M\norm{y}$. For $x,y\in E_+$, $y$ dominates $x$ if $x\le by$ for some $b>0$ (see, e.g.,~\cite[Section~4]{LN}). The space $E$ is a real Banach lattice if for all $x,y\in E$, both the supremum $x\vee y$ and the infimum $x\wedge y$ exist in $E$, and $|x|\le|y|$ implies $\norm{x}\le\norm{y}$, where $|x|=x\vee(-x)$ and $x^+=x\vee0$. A map $\mathcal P\colon E_+\to E_+$ is homogeneous if $\mathcal P(tx)=t\mathcal P(x)$ for all $x\in E_+$ and $t\ge0$, order-preserving if $x\le y$ implies $\mathcal P(x)\le\mathcal P(y)$, and subadditive if $\mathcal P(x+y)\le\mathcal P(x)+\mathcal P(y)$ for all $x,y\in E_+$ (see, e.g.,~\cite[Section~1]{Peperko2018}).

For a continuous homogeneous map $\mathcal P\colon E_+\to E_+$, its cone spectrum is
\[
    \sigma_{E_+}(\mathcal P)=\{\lambda\ge0:\mathcal P(u)=\lambda u \text{ for some }u\in E_+\setminus\{0\}\}.
\]
Define
\[
    \norm{\mathcal P}_{E_+} :=\sup\{\norm{\mathcal P(x)}: x\in E_+,\ \norm{x}\le1\}.
\]
If this supremum is finite, then $\mathcal P$ is said to be bounded. For maps $\mathcal P_k\colon E_+\to E_+$, $k\ge1$, we also define
\[
    \norm{\mathcal P-\mathcal P_k}_{E_+} :=\sup\{\norm{\mathcal P(x)-\mathcal P_k(x)}: x\in E_+,\ \norm{x}\le1\}.
\]
The Bonsall cone spectral radius~\cite{Bonsall1958} is defined by
\begin{equation}\label{eq:bonsall-radius}
    \widetilde r_{E_+}(\mathcal P) =\lim_{m\to\infty}\norm{\mathcal P^m}_{E_+}^{1/m} =\inf_{m\ge1}\norm{\mathcal P^m}_{E_+}^{1/m}.
\end{equation}
Following~\cite{LN,MPN2002}, the cone spectral radius of $\mathcal P$ is defined by
\[
    r_{E_+}(\mathcal P)=\sup_{x\in E_+}\mu_{\mathcal P}(x), \qquad \mu_{\mathcal P}(x)=\limsup_{m\to\infty}\norm{\mathcal P^m(x)}^{1/m}.
\]
One always has $r_{E_+}(\mathcal P)\le\widetilde r_{E_+}(\mathcal P)$. Without additional assumptions, the inequality can be strict (see, e.g.,~\cite[Theorem~2.1 and Section~3]{Gripenberg2015}). When $\mathcal P^m$ is compact for some integer $m\ge1$, one has $\widetilde r_{E_+}(\mathcal P)=r_{E_+}(\mathcal P)$ (see, e.g.,~\cite[Theorems~2.2 and~2.3]{MPN2002} and~\cite[Theorem~3.4]{MPN2010}).

We next recall some useful definitions.

\begin{definition}[see, e.g.,~{\cite[Theorem~6.3]{Schaefer1974}}]\label{def:quasi-interior}
Let $E$ be a real Banach lattice with positive cone $E_+$ and dual cone $E_+^*=\{\varphi\in E^*:\varphi(x)\ge0\text{ for all }x\in E_+\}$. A vector $u\in E_+$ is a quasi-interior point of $E_+$ if $\varphi(u)>0$ for all $\varphi\in E_+^*\setminus\{0\}$, or equivalently, if $\norm{x-x\wedge nu}\to0$ as $n\to\infty$ for all $x\in E_+$.
\end{definition}

\begin{definition}[see, e.g.,~{\cite[Section~3]{Sawashima1964}}]\label{def:nonsupporting}
Let $E$ be a real Banach lattice with positive cone $E_+$. A map $\mathcal P\colon E_+\to E_+$ is semi-nonsupporting if for every $x\in E_+\setminus\{0\}$ and $\varphi\in E_+^*\setminus\{0\}$ there exists $n\ge1$ such that $\varphi(\mathcal P^n(x))>0$, and nonsupporting if for each such pair $(x,\varphi)$ this inequality holds for all sufficiently large $n$.
\end{definition}

The following lemma guarantees the existence of an eigenvector associated with a positive cone spectral radius.

\begin{lemma}[see, e.g.,~{\cite[Theorem~2.1]{Nussbaum1981} and~\cite[Section~1]{LN}}]\label{lem:radius-eigenvector}
Let $\mathcal P\colon E_+\to E_+$ be continuous, compact, homogeneous, and order-preserving. If $r_{E_+}(\mathcal P)>0$, then there exists $u\in E_+$ such that
\[
    \mathcal P(u)=r_{E_+}(\mathcal P)u,\qquad \norm{u}=1.
\]
\end{lemma}

We also recall the following results from~\cite[Lemmas~2.2, 2.3, and~4.3]{LN}.

\begin{lemma}\label{lem:subeigenvector}
Let $\mathcal P\colon E_+\to E_+$ be continuous, homogeneous, and order-preserving. If $av\le\mathcal P(v)$ for some $a>0$ and $v\in E_+\setminus\{0\}$, then $a\le r_{E_+}(\mathcal P)$.
\end{lemma}

\begin{lemma}\label{lem:comparison}
Let $\mathcal P\colon E_+\to E_+$ be homogeneous and order-preserving. Suppose that $x,y\in E_+\setminus\{0\}$, $x\le by$ for some $b>0$, and
\[
    ax\le\mathcal P(x),\qquad \mathcal P(y)\le cy, \qquad a,c\ge0.
\]
Then $a\le c$.
\end{lemma}

\begin{lemma}\label{lem:general-upper}
Let $E_+$ be a closed cone in a real Banach space $E$, and let $\mathcal P,\mathcal P_k\colon E_+\to E_+$, $k\ge1$, be continuous, compact, homogeneous, and order-preserving maps. If $\norm{\mathcal P_k-\mathcal P}_{E_+}\to0$, then
\[
    \limsup_{k\to\infty}r_{E_+}(\mathcal P_k) \le r_{E_+}(\mathcal P).
\]
\end{lemma}

The following lemma provides a sufficient condition for continuity.

\begin{lemma}[see {\cite[Theorem~2.5]{LN}}]\label{lem:spectral-gap}
Let $E_+$ be a closed cone in a real Banach space $E$, and let $\mathcal P\colon E_+\to E_+$ be continuous, compact, homogeneous, and order-preserving. Suppose that either $r_{E_+}(\mathcal P)=0$, or there exists a sequence $0<a_1<a_2<\cdots$ such that \(a_j\notin\sigma_{E_+}(\mathcal P)\) and \(a_j\to r_{E_+}(\mathcal P)\). Then $\mathcal P$ has a continuous cone spectral radius. In particular, this holds if $\sigma_{E_+}(\mathcal P)\cap(0,\infty)$ is finite.
\end{lemma}

\section{Proof of Theorem~\ref{thm:relative}}\label{sec:relative}

In~\cite[Corollary~4.4]{LN}, continuity of the cone spectral radius is established for maps admitting an interior eigenvector. Motivated by the discussion of cone parts and relative interiors of faces in~\cite[Section~5]{LN}, we extend this result to cones with possibly empty interior by proving Theorem~\ref{thm:relative} in this section. To this end, we first recall the definition of the relative interior.

\begin{definition}[see, e.g.,~{\cite[Definition~3.16]{AO2017}}]\label{def:relint}
The relative interior of $C$, denoted by $\relint C$, is given by
\[
    \relint C=\{u\in C: B_X(u,\delta)\cap\spanop C\subseteq C \text{ for some }\delta>0\},
\]
where $B_X(u,\delta)=\{x\in X:\norm{x-u}<\delta\}$.
\end{definition}

The following lemma is useful.

\begin{lemma}\label{lem:relativeG}
Let $C$ be a closed cone in a real Banach space $X$. If $x\in\relint C$, then $x$ dominates every point of $C$.
\end{lemma}

\begin{proof}
Since $x\in\relint C$, there exists $\delta>0$ such that $B_X(x,\delta)\cap\spanop C\subseteq C$. For any $y\in C$, choose $a>0$ such that $\norm{y}/a<\delta$. Then $x-y/a\in C$, and hence $y\le ax$.
\end{proof}

Another useful basic lemma is the following.

\begin{lemma}\label{lem:interior-upper}
Let $C$ be a closed cone in a real Banach space $X$, and let $f\colon C\to C$ be continuous, homogeneous, and order-preserving. Suppose that $f(u)\le bu$ for some $u\in\relint C$ and $b\ge0$. If either of the following conditions holds:
\begin{itemize}
    \item[\textup{(i)}] $C$ is normal;
    \item[\textup{(ii)}] $f$ is compact,
\end{itemize}
then $r_C(f)\le b$. In particular, if $f(u)=bu$, then $r_C(f)=b$.
\end{lemma}

\begin{proof}
Since $u\in\relint C$, there exists $\delta>0$ such that $B_X(u,\delta)\cap\spanop C\subseteq C$. Thus, for every $x\in C\setminus\{0\}$, we have $u-\frac{\delta x}{2\norm{x}}\in C$, and hence $x\le\frac{2\norm{x}}{\delta}u$.

(i) By order preservation and homogeneity,
\[
    0\le f^m(x) \le\frac{2\norm{x}}{\delta}f^m(u) \le\frac{2\norm{x}}{\delta}b^m u, \qquad m\ge1.
\]
Since $C$ is normal, there exists $M>0$ such that $\norm{f^m(x)}\le\frac{2M\norm{x}\norm{u}}{\delta}b^m$ for all $m\ge1$. Hence $\mu_f(x)\le b$ for every $x\in C$, so $r_C(f)\le b$.

(ii) If $r_C(f)=0$, the bound holds trivially since $b\ge0$. If $r_C(f)>0$, Lemma~\ref{lem:radius-eigenvector} yields $v\in C\setminus\{0\}$ with $f(v)=r_C(f)v$. Since $v\le\frac{2\norm{v}}{\delta}u$, applying Lemma~\ref{lem:comparison} to $v$ and $u$ yields $r_C(f)\le b$.

If $f(u)=bu$, then $r_C(f)\ge b$ by Lemma~\ref{lem:subeigenvector} for $b>0$ and trivially for $b=0$, so $r_C(f)=b$.
\end{proof}

We now use Lemma~\ref{lem:interior-upper} to prove Theorem~\ref{thm:relative}.

\begin{proof}[Proof of Theorem~\ref{thm:relative}]
(i) Suppose that $C$ is normal. Fix $\epsilon>0$ and choose $\delta>0$ with $B_X(u,\delta)\cap\spanop C\subseteq C$. For all sufficiently large $k$, $\norm{f_k(u)-f(u)}\le\norm{u}\norm{f_k-f}_C<\epsilon\delta$, so $u\pm\epsilon^{-1}(f_k(u)-f(u))\in C$ and
\begin{equation}\label{eq:relative-bounds}
    \bigl(r_C(f)-\epsilon\bigr)u \le f_k(u) \le\bigl(r_C(f)+\epsilon\bigr)u.
\end{equation}
It follows from the left-hand inequality in~\eqref{eq:relative-bounds} that $r_C(f_k)\ge r_C(f)-\epsilon$, trivially if $r_C(f)\le\epsilon$ and by Lemma~\ref{lem:subeigenvector} otherwise. Furthermore, since $u\in\relint C$ and $r_C(f)+\epsilon>0$, applying Lemma~\ref{lem:interior-upper}(i) to $f_k$ with the right-hand inequality in~\eqref{eq:relative-bounds} yields $r_C(f_k)\le r_C(f)+\epsilon$. Thus $r_C(f)-\epsilon\le r_C(f_k)\le r_C(f)+\epsilon$ for all sufficiently large $k$. Letting $k\to\infty$ and $\epsilon\to0$, we deduce that $r_C(f_k)\to r_C(f)$.

(ii) Assume now that $f$ is compact. As in~\textup{(i)}, we obtain $\liminf_{k\to\infty}r_C(f_k)\ge r_C(f)$. On the other hand, in view of~\cite[Theorem~7.1(b)]{Thieme2024}, we have
\[
    \limsup_{k\to\infty}r_C(f_k) \le\limsup_{k\to\infty}\widetilde r_C(f_k) \le\widetilde r_C(f)=r_C(f).
\]
Consequently, $r_C(f_k)\to r_C(f)$ as $k\to\infty$.
\end{proof}

\begin{remark}
Theorem~\ref{thm:relative} can also be deduced from results in~\cite{LN,Thieme2024}. Since $u\in\relint C$, the convergence $\norm{f_k-f}_C\to0$ implies pointwise convergence in the order-unit norm induced by $u$. Lower semicontinuity therefore follows from~\cite[Theorem~10.2]{Thieme2024}. Alternatively, because $C$ satisfies condition~$\mathsf{G}$ at $u$, the argument in the proof of~\cite[Theorem~4.1]{LN} carries over. Upper semicontinuity in cases~(i) and~(ii) follows from~\cite[Theorems~6.11(a) and~7.1(b)]{Thieme2024}, respectively.
\end{remark}

\section{Proof of Theorem~\ref{thm:finite-general}}\label{sec:finite-general}

In this section, we consider finite-dimensional cones, where Theorem~\ref{thm:relative} cannot be used directly because a continuous, homogeneous, order-preserving map need not have an eigenvector in $\relint C$ associated with its cone spectral radius. Using an iterative perturbation argument, we prove Theorem~\ref{thm:finite-general} and deduce continuity of the cone spectral radius on the positive semidefinite cone $\Pos_n(\R)$.

\begin{proof}[Proof of Theorem~\ref{thm:finite-general}]
Fix $w\in\relint C$. There exist $\ell\in X^*$ and $c>0$ such that $\norm{x}\le c\ell(x)$ for all $x\in C$, so $\Sigma_\ell=\{x\in C:\ell(x)=1\}$ is compact.

By Lemma~\ref{lem:general-upper}, $\limsup_{k\to\infty}r_C(f_k)\le r_C(f)$. It remains to prove that $\liminf_{k\to\infty}r_C(f_k)\geq r_C(f)$. Suppose, for a contradiction, that $\liminf_{k\to\infty}r_C(f_k)<r_C(f)$. Passing to a subsequence, we may assume that $r_C(f_k)\to\rho<r_C(f)$. We divide the proof into three steps.

\textbf{Step 1.} Show that there exists $v\notin\relint C$ such that $f(v)=\rho v$.

For each $k$ and $\epsilon>0$, define
\[
    f_{k,\epsilon}(x)=f_k(x)+\epsilon\ell(x)w, \qquad x\in C.
\]
These maps are continuous, homogeneous, and order-preserving. Moreover, $f_{k,\epsilon}\ge f_k$ and $\norm{f_{k,\epsilon}-f_k}_C\to0$ as $\epsilon\to0$. Lemmas~\ref{lem:radius-eigenvector} and~\ref{lem:subeigenvector} give $r_C(f_{k,\epsilon})\ge r_C(f_k)$ when $r_C(f_k)>0$, and the inequality is immediate when $r_C(f_k)=0$. Using Lemma~\ref{lem:general-upper} as $\epsilon\to0$, choose $0<\epsilon_k<1/k$ such that $r_C(f_k)\le r_C(f_{k,\epsilon_k})\le r_C(f_k)+1/k$. Moreover, $f_{k,\epsilon_k}(w)\ge\epsilon_k\ell(w)w$, so Lemma~\ref{lem:subeigenvector} yields $r_C(f_{k,\epsilon_k})>0$.

Replacing $f_k$ by $f_{k,\epsilon_k}$, we still have $\norm{f_k-f}_C\to0$, $r_C(f_k)\to\rho$ and $r_C(f_k)>0$. By Lemma~\ref{lem:radius-eigenvector}, there exists $x_k\in\relint C\cap\Sigma_\ell$ such that $f_k(x_k)=r_C(f_k)x_k$. Passing to a subsequence, $x_k\to v\in\Sigma_\ell$, and letting $k\to\infty$ yields $f(v)=\rho v$. If $v\in\relint C$, then Lemma~\ref{lem:interior-upper} gives $r_C(f)=\rho$, a contradiction. Therefore $v\notin\relint C$.

\textbf{Step 2.} Construct $g$ and $a>\rho$ such that $g(y)=ay$ for some $y\notin\relint C$.

Since \(\rho<r_C(f)\), we can choose $t>0$ and $a$ such that $\rho+t<a<r_C(f)$. Since $r_C(f_k)\to\rho$, we have $r_C(f_k)+t<a$ for all sufficiently large $k$. We then have the following claim.

\emph{Claim 1.} For each sufficiently large $k$, there exists $z_k\in\relint C$ satisfying
\begin{equation}\label{eq:finite-general-zk}
    az_k=f_k(z_k)+t\ell(z_k)x_k+w.
\end{equation}

To prove Claim~1, define
\[
    T_k(x)=a^{-1}\bigl(f_k(x)+t\ell(x)x_k+w\bigr), \qquad x\in C.
\]
Observe that $x_k\in\relint C$ and $a-r_C(f_k)-t>0$. Thanks to Lemma~\ref{lem:relativeG}, there exists $b_k>0$ such that $w\le b_k(a-r_C(f_k)-t)x_k$. Using $\ell(x_k)=1$ and $f_k(x_k)=r_C(f_k)x_k$, we obtain $T_k(b_kx_k)\le b_kx_k$. Set $u_j=T_k^j(0)$. Then $0\le u_j\le u_{j+1}\le b_kx_k$ for all $j\ge0$, so $\ell(u_j)$ converges. For $m>j$,
\[
    \norm{u_m-u_j} \le c\ell(u_m-u_j) =c\bigl(\ell(u_m)-\ell(u_j)\bigr).
\]
Thus $(u_j)$ is a Cauchy sequence. Its limit $z_k$ is a fixed point of $T_k$, and $z_k\ge T_k(0)=w/a$ implies $z_k\in\relint C$. This proves Claim~1.

Set $y_k=\frac{z_k}{\ell(z_k)}$. Dividing~\eqref{eq:finite-general-zk} by $\ell(z_k)$ gives
\[
    ay_k=f_k(y_k)+tx_k+\frac{w}{\ell(z_k)}.
\]
Define
\[
    g_k(x)=f_k(x)+\ell(x) \left(tx_k+\frac{w}{\ell(z_k)}\right), \qquad x\in C.
\]
Then $g_k(y_k)=ay_k$. Since $y_k\in\relint C\cap\Sigma_\ell$, Lemma~\ref{lem:interior-upper} yields $r_C(g_k)=a$.

Define
\[
    g(x)=f(x)+t\ell(x)v,\qquad x\in C.
\]
To show that $g_k\to g$, it suffices to prove the following claim.

\emph{Claim 2.} $\ell(z_k)\to\infty$.

Since $g\ge f$ and $r_C(f)>0$, Lemmas~\ref{lem:radius-eigenvector} and~\ref{lem:subeigenvector} give $r_C(g)\ge r_C(f)>a$. Suppose that $\ell(z_k)$ is bounded along a subsequence. Since $\norm{z_k}\le c\ell(z_k)$, passing to a subsequence gives $z_k\to z\in C$. Taking the limit in \eqref{eq:finite-general-zk} yields $az=g(z)+w$. Moreover, $z\ge w/a$, so $z\in\relint C$. Since $g(z)\le az$, Lemma~\ref{lem:interior-upper} gives $r_C(g)\le a$, a contradiction. This proves Claim~2.

By compactness of $\Sigma_\ell$, passing to a subsequence, we have $y_k\to y\in\Sigma_\ell$. Taking the limit in $g_k(y_k)=ay_k$ gives
\begin{equation}\label{eq:finite-general-limiting-eigenvector}
    g(y)=f(y)+tv=ay.
\end{equation}
Since $a<r_C(g)$, Lemma~\ref{lem:interior-upper} shows that $y\notin\relint C$. Thus $(g,g_k,a,y_k,y)$ satisfies the same conditions as $(f,f_k,\rho,x_k,v)$ for the construction in Step~2.

\textbf{Step 3.} Iterate the construction in Step~2 to obtain a contradiction and complete the proof.

For $u\in C\setminus\{0\}$, set
\[
    D(u)=\{x\in C:x\le bu\text{ for some }b>0\}, \qquad V(u)=\spanop D(u).
\]
Obviously, $V(u)\cap C=D(u)$. We have the following claim.

\emph{Claim 3.} $\dim V(y)\ge\dim V(v)+1$.

If Claim~3 holds, repeating Step~2 yields subspaces of $X$ of strictly increasing dimension, which is impossible since $\dim X<\infty$.

We now prove Claim~3. In view of~\eqref{eq:finite-general-limiting-eigenvector}, $tv\le ay$, so $D(v)\subseteq D(y)$ and $V(v)\subseteq V(y)$. We claim that $y\notin V(v)$. Indeed, if $y\in V(v)$, then $y\in V(v)\cap C=D(v)$, so $y\le bv$ for some $b>0$. Since $g(y)=ay$ and $g(v)=(\rho+t)v$, Lemma~\ref{lem:comparison} gives $a\le\rho+t$, contradicting $a>\rho+t$. Thus $y\in V(y)\setminus V(v)$, so $V(v)\oplus\spanop\{y\}\subseteq V(y)$, and hence $\dim V(y)\ge\dim V(v)+1$.
\end{proof}

As a direct consequence, Theorem~\ref{thm:finite-general} holds on the nonpolyhedral cone $\Pos_n(\R)$ considered in~\cite[Section~5]{LN}, yielding the following corollary.

\begin{corollary}\label{cor:finite-psd}
Let $n\ge2$ and let $C=\Pos_n(\R)$ be the cone of real symmetric positive semidefinite $n\times n$ matrices. If $f\colon C\to C$ is a continuous, homogeneous, order-preserving map, then $f$ has a continuous cone spectral radius.
\end{corollary}

In particular, Corollary~\ref{cor:finite-psd} shows that the map $g$ in~\cite[Example~5.1]{LN} has a continuous cone spectral radius.

\section{Continuity on Banach lattices and product cones}\label{sec:compact}

In this section, we extend our continuity results to cones with possibly empty relative interior. Using quasi-interior points together with conditions~\conditionref{eq:compact-increment} and~\conditionref{eq:compact-increment-prime}, we prove Theorems~\ref{thm:compact-qi} and~\ref{thm:zero-components} and derive several consequences on Banach lattices and finite product cones.

\subsection{Proof of Theorem~\ref{thm:compact-qi}}
In infinite-dimensional Banach lattices, the positive cone often has empty relative interior, so Theorem~\ref{thm:relative} is unavailable. Quasi-interior points provide a natural substitute, but an additional assumption is needed, as Example~\ref{ex:compact-nonsupport} shows that a map may admit a quasi-interior eigenvector for every positive cone eigenvalue yet fail to have a continuous cone spectral radius. To prove Theorem~\ref{thm:compact-qi}, we recall condition~\conditionref{eq:compact-increment} from Section~\ref{sec:intro}: for a map $f\colon C\to C$,
\begin{itemize}
    \item[\textnormal{\bfseries(\conditionD)}] if $f(u)\le\lambda u$ for some quasi-interior point $u\in C$ and $\lambda\ge0$, then $r_C(f)\le\lambda$.
\end{itemize}

We are now ready to prove Theorem~\ref{thm:compact-qi}.

\begin{proof}[Proof of Theorem~\ref{thm:compact-qi}]
If $r_C(f)=0$, continuity follows from Lemma~\ref{lem:general-upper}. Suppose now that $r_C(f)>0$. By Lemma~\ref{lem:radius-eigenvector}, $r_C(f)\in\sigma_C(f)\cap(0,\infty)$. Conversely, for any $\lambda\in\sigma_C(f)\cap(0,\infty)$, there exists a quasi-interior point $u\in C$ with $f(u)=\lambda u$. Applying condition~\conditionref{eq:compact-increment} and Lemma~\ref{lem:subeigenvector} gives $r_C(f)\le\lambda$ and $\lambda\le r_C(f)$, respectively, so $\lambda=r_C(f)$. Hence $\sigma_C(f)\cap(0,\infty)=\{r_C(f)\}$, and Lemma~\ref{lem:spectral-gap} implies that $f$ has a continuous cone spectral radius.
\end{proof}

Combining the definition of a semi-nonsupporting map with Theorem~\ref{thm:compact-qi} yields the following result.

\begin{corollary}\label{cor:compact-seminonsupport}
Let $X$ be a real Banach lattice with positive cone $C$, and let $f\colon C\to C$ be a continuous, compact, homogeneous, order-preserving, and semi-nonsupporting map satisfying condition~\conditionref{eq:compact-increment}. Then $f$ has a continuous cone spectral radius.
\end{corollary}

Condition~\conditionref{eq:compact-increment} can also be obtained from condition~\conditionref{eq:compact-increment-prime} introduced in Section~\ref{sec:intro}. Recall that for a map $f\colon C\to C$,
\begin{itemize}
    \item[\textnormal{\bfseries(\conditionDprime)}] there exists a continuous, compact, homogeneous map $H\colon C\to C$ such that $f(x+y)\le f(x)+H(y)$ for all $x,y\in C$.
\end{itemize}

In particular, condition~\conditionref{eq:compact-increment-prime} holds for compact subadditive maps with $H=f$. For positive compact linear operators, the upper bound in condition~\conditionref{eq:compact-increment} follows from~\cite[Theorem~2.4]{Drnovsek2000}. The following lemma extends it to nonlinear maps satisfying condition~\conditionref{eq:compact-increment-prime}.

\begin{lemma}\label{lem:quasi-super}
Let $X$ be a real Banach lattice with positive cone $C$, and let $f\colon C\to C$ be a continuous, homogeneous, and order-preserving map satisfying condition~\conditionref{eq:compact-increment-prime}. Then $f$ satisfies condition~\conditionref{eq:compact-increment}.
\end{lemma}

\begin{proof}
Suppose that $f(u)\le\lambda u$ for some quasi-interior point $u\in C$ and $\lambda\ge0$. We divide the proof into two steps.

\textbf{Step 1.} Construct a sequence $(w_n)$ with $\norm{w_n}\le\eta^n\norm{x}$ such that $H(w_n)\le t\norm{w_n}u+w_{n+1}$.

By condition~\conditionref{eq:compact-increment-prime}, there exists a continuous, compact, homogeneous map $H\colon C\to C$ such that $f(x+y)\le f(x)+H(y)$ for all $x,y\in C$. Since $f$ is homogeneous, $f(0)=0$, and hence $f(x)\le H(x)$ for all $x\in C$. We begin with the following claim.

\emph{Claim 1.} For any $\eta>0$, there exists $t>0$ such that
\begin{equation}\label{eq:quasi-super-H}
    \norm{\bigl(H(y)-t\norm{y}u\bigr)^+} \le\eta\norm{y},\qquad y\in C.
\end{equation}

Indeed, since $H$ is compact, $K:=\overline{H(\{y\in C:\norm{y}\le1\})}$ is compact. Since $u$ is quasi-interior, we have $\norm{(h-mu)^+}=\norm{h-h\wedge mu}\to0$ for all $h\in K$ (see~\cite[Theorem~6.3]{Schaefer1974}). Dini's theorem~\cite[Theorem~7.13]{Rudin1976} then gives
\[
    \sup_{h\in K}\norm{(h-mu)^+}\to0 \qquad\text{as }m\to\infty.
\]
Hence, for any $\eta>0$, there exists $t>0$ such that $\norm{(H(y)-tu)^+}\le\eta$ for all $y\in C$ with $\norm{y}\le1$. By homogeneity of $H$, \eqref{eq:quasi-super-H} follows for all $y\in C\setminus\{0\}$, and the case $y=0$ is trivial.

For $x\in C$, set $w_0:=x$ and $w_{n+1}:=\bigl(H(w_n)-t\norm{w_n}u\bigr)^+$ for $n\ge0$. In view of~\eqref{eq:quasi-super-H}, $\norm{w_{n+1}}\le\eta\norm{w_n}$, so $\norm{w_n}\le\eta^n\norm{x}$ for all $n\ge0$. Moreover,
\[
    H(w_n)\le t\norm{w_n}u+w_{n+1}.
\]

\textbf{Step 2.} Estimate the iterates $f^n(x)$ and deduce $r_C(f)\le\lambda$.

We begin with the following observation.

\emph{Claim 2.} For each $n\ge1$,
\[
    0\le f^n(x) \le tn(\lambda+\eta)^{n-1}\norm{x}u+w_n.
\]

We prove Claim~2 by induction on $n$. For $n=1$, this follows from $f(x)\le H(x)= H(w_0)\le t\norm{x}u+w_1$. If Claim 2 holds for $n$, then
\[
    \begin{aligned}
        f^{n+1}(x) &\le f\bigl(tn(\lambda+\eta)^{n-1}\norm{x}u+w_n\bigr)\\
        &\le tn(\lambda+\eta)^{n-1}\norm{x}f(u)+H(w_n)\\
        &\le t\bigl(n\lambda(\lambda+\eta)^{n-1} +\eta^n\bigr)\norm{x}u+w_{n+1}\\
        &\le t(n+1)(\lambda+\eta)^n\norm{x}u+w_{n+1},
    \end{aligned}
\]
which completes the proof of Claim~2.

Since $X$ is a Banach lattice, Claim~2 yields, for all $x\in C$ and $n\ge1$,
\[
    \norm{f^n(x)} \le\bigl(tn(\lambda+\eta)^{n-1}\norm{u}+\eta^n\bigr)\norm{x} \le(\lambda+\eta)^n \left(\frac{tn\norm{u}}{\lambda+\eta}+1\right)\norm{x}.
\]
Then $\mu_f(x)\le\lambda+\eta$. Thus $r_C(f)\le\lambda+\eta$, and letting $\eta\to0$ yields $r_C(f)\le\lambda$.
\end{proof}

Since a compact subadditive map $f\colon C\to C$ satisfies condition~\conditionref{eq:compact-increment-prime} with $H=f$, combining Theorem~\ref{thm:compact-qi}, Corollary~\ref{cor:compact-seminonsupport}, and Lemma~\ref{lem:quasi-super} yields the following corollary.

\begin{corollary}\label{cor:compact-subadditive}
Let $X$ be a real Banach lattice with positive cone $C$, and let $f\colon C\to C$ be continuous, compact, homogeneous, order-preserving, and subadditive. If for every $\lambda\in\sigma_C(f)\cap(0,\infty)$ there exists a quasi-interior point $u\in C$ such that $f(u)=\lambda u$, then $f$ has a continuous cone spectral radius. In particular, this holds if $f$ is semi-nonsupporting.
\end{corollary}

\subsection{Proof of Theorem~\ref{thm:zero-components}}\label{sec:zero-components}

Theorems~\ref{thm:relative} and~\ref{thm:compact-qi} require eigenvectors to lie in $\relint C$ or be quasi-interior points of $C$. On a finite product cone $C=C_1\times\cdots\times C_m$, however, an eigenvector may have zero components, so neither condition holds. We overcome this difficulty in Theorem~\ref{thm:zero-components} by assuming only that each nonzero component is a quasi-interior point of $C_i$. We are now ready to give its proof.

\begin{proof}[Proof of Theorem~\ref{thm:zero-components}]
We divide the proof into three steps.

\textbf{Step 1.} Construct an invariant subcone on which $f$ satisfies condition~\conditionref{eq:compact-increment-prime}.

For any $\lambda\in\sigma_C(f)\cap(0,\infty)$, choose $u\in C\setminus\{0\}$ with $f(u)=\lambda u$ such that each nonzero $u_i$ is a quasi-interior point of $C_i$. Set
\[
    \mathcal X=\{x\in X:x_i=0\text{ for }i\notin\mathcal I\},\qquad \mathcal C=\mathcal X\cap C,
\]
where $\mathcal I=\{1\le i\le m:u_i\ne0\}$. Then $\mathcal X$ is a real Banach lattice with positive cone $\mathcal C$, and $u$ is a quasi-interior point of $\mathcal C$. For any $x\in\mathcal C$ and $n\ge1$, we have $0\le f(x\wedge nu)\le f(nu)=n\lambda u$. Since $u_i=0$ for $i\notin\mathcal I$, it follows that $f(x\wedge nu)\in\mathcal C$. Moreover, $x\wedge nu\to x$ as $n\to\infty$, which implies $f(x)\in\mathcal C$. Hence $f(\mathcal C)\subseteq\mathcal C$.

By condition~\conditionref{eq:compact-increment-prime}, there exists a continuous, compact, homogeneous map $H\colon C\to C$ such that
\begin{equation}\label{eq:zero-components-increment}
    f(x+y)\le f(x)+H(y),\qquad x,y\in C.
\end{equation}
Let $P\colon X\to\mathcal X$ be the projection operator. For $x,y\in\mathcal C$, applying $P$ to \eqref{eq:zero-components-increment} yields
\[
    f(x+y)=Pf(x+y)\le Pf(x)+PH(y)=f(x)+PH(y).
\]
Since $PH|_{\mathcal C}\colon\mathcal C\to\mathcal C$ is continuous, compact, and homogeneous, $f|_{\mathcal C}$ satisfies condition~\conditionref{eq:compact-increment-prime} on $\mathcal C$.

\textbf{Step 2.} Show that the index set $\mathcal I$ corresponds to at most one positive eigenvalue.

Since $u$ is a quasi-interior point of $\mathcal C$ and $f(u)=\lambda u$, Lemmas~\ref{lem:quasi-super} and~\ref{lem:subeigenvector} give
\begin{equation}\label{eq:zero-components-restricted-radius}
    r_{\mathcal C}(f|_{\mathcal C})=\lambda.
\end{equation}
Suppose $\mu\in\sigma_C(f)\cap(0,\infty)$ and there exists $v\in C\setminus\{0\}$ such that $f(v)=\mu v$, $\{1\le i\le m:v_i\ne0\}=\mathcal I$, and each nonzero $v_i$ is a quasi-interior point of $C_i$. Then $v$ is also a quasi-interior point of $\mathcal C$, and applying Lemmas~\ref{lem:quasi-super} and~\ref{lem:subeigenvector} to $f|_{\mathcal C}(v)=\mu v$ yields $\mu=\lambda$ by \eqref{eq:zero-components-restricted-radius}.

\textbf{Step 3.} Show that $f$ has finitely many positive eigenvalues and complete the proof.

By Step~2, each nonempty subset $\mathcal I\subseteq\{1,\ldots,m\}$ corresponds to at most one eigenvalue in $\sigma_C(f)\cap(0,\infty)$. Since $\{1,\ldots,m\}$ has $2^m-1$ nonempty subsets, we obtain $\#\bigl(\sigma_C(f)\cap(0,\infty)\bigr)\le 2^m-1$. Continuity of the cone spectral radius then follows from Lemma~\ref{lem:spectral-gap}.
\end{proof}

The bound $2^m-1$ is already sharp on $\R_+^m$ (see~\cite[Section 5]{LN}). Combining Theorem~\ref{thm:zero-components} with the definition of quasi-interior points yields the following result.

\begin{corollary}\label{cor:zero-components:orbits}
Let $X=X_1\times\cdots\times X_m$ and $C=C_1\times\cdots\times C_m$ be as in Theorem~\ref{thm:zero-components}, and let $f\colon C\to C$ be a continuous, compact, homogeneous, and order-preserving map satisfying condition~\conditionref{eq:compact-increment-prime}. Suppose that for every $x\in C\setminus\{0\}$ and $1\le i\le m$, one of the following holds:
\begin{itemize}
    \item[\textup{(i)}] $[f^n(x)]_i=0$ for all $n\ge1$;
    \item[\textup{(ii)}] for every $\varphi_i\in C_i^*\setminus\{0\}$, there exists $n\ge1$ such that $\varphi_i([f^n(x)]_i)>0$.
\end{itemize}
Then $f$ has a continuous cone spectral radius.
\end{corollary}

When nonzero eigenvector components lie in the relative interiors of their respective cones, condition~\conditionref{eq:compact-increment-prime} is no longer needed and Theorem~\ref{thm:zero-components} extends to products of arbitrary closed cones in real Banach spaces.

\begin{proposition}\label{prop:zero-components:relative}
Let $X_1,\ldots,X_m$ be real Banach spaces with closed cones $C_1,\ldots,C_m$, respectively, and set $X=X_1\times\cdots\times X_m$ and $C=C_1\times\cdots\times C_m$. Let $f\colon C\to C$ be a continuous, compact, homogeneous, and order-preserving map. Suppose that for every $\lambda\in\sigma_C(f)\cap(0,\infty)$ there exists $u\in C\setminus\{0\}$ with $f(u)=\lambda u$ such that $u_i\in\{0\}\cup\relint C_i$ for each $1\le i\le m$. Then $f$ has a continuous cone spectral radius.
\end{proposition}

\begin{proof}
The proof is similar to that of Theorem~\ref{thm:zero-components} and is omitted.
\end{proof}

\section{Examples}\label{sec:examples}

In this section, we present three examples illustrating conditions~\conditionref{eq:compact-increment} and~\conditionref{eq:compact-increment-prime}. These examples concern a compact nonsupporting map on $\ell^1_+$, a non-subadditive pair formation map, and a mosquito model with sex-dependent diffusion and mortality.

\subsection{A counterexample on $\ell^1_+$}

Earlier examples showing that the cone spectral radius can fail to be continuous in infinite dimensions were constructed on cones of convex functions (see~\cite[Section~3]{LN} and~\cite[Section~10.4]{Thieme2024}). The following example on $\ell^1_+$ shows that the cone spectral radius can still fail to be continuous even when both the limit map and its approximations are compact and nonsupporting.

\begin{example}\label{ex:compact-nonsupport}
Let $X=\ell^1$ and $C=\ell^1_+$, and set
\[
    a=(2^{-j})_{j\ge1},\qquad b=(4^{-j})_{j\ge1}.
\]
Let $S\colon\ell^1\to\ell^1$ be the left shift operator, $Sx=(x_{j+1})_{j\ge1}$. For $k\ge1$, define the projection $P_k\colon\ell^1\to\ell^1$ by
\[
    P_kx=(x_1,\ldots,x_k,0,0,\ldots).
\]
Define $Q,F,F_k\colon C\to C$ by
\[
    Q(x)=(2Sx)\wedge(\norm{x}_1a),\qquad F(x)=Q(x)+\norm{x}_1b,\qquad F_k(x)=P_kQ(x)+\norm{x}_1b.
\]
Then the following statements are valid:
\begin{itemize}
    \item[\textup{(i)}] $F$ and $F_k$ are continuous, compact, homogeneous, order-preserving, and nonsupporting. Moreover, $\norm{F-F_k}_C\to0$ as $k\to\infty$;
    \item[\textup{(ii)}] $\sigma_C(F)=[\frac56,1]$;
    \item[\textup{(iii)}] $r_C(F)=1$, and $F$ does not satisfy condition~\conditionref{eq:compact-increment};
    \item[\textup{(iv)}] $r_C(F_k)\le\frac56$ for each $k\ge1$.
\end{itemize}
Consequently, $F$ does not have a continuous cone spectral radius.

\begin{proof}
(i) Obviously, $F$ and $F_k$ are continuous, homogeneous, and order-preserving. For $x\in C$ with $\norm{x}_1\le1$, we have $0\le F_k(x)\le F(x)\le a+b$. Since order intervals in $\ell^1$ are norm compact (see~\cite[p.~102, Exercise~11]{AbramovichAliprantis2002}), both $F$ and $F_k$ are compact. For each $x\in C\setminus\{0\}$, we have $\norm{x}_1>0$ and $F(x),F_k(x)\ge\norm{x}_1b$. Since $b_j>0$ for all $j\ge1$, $\varphi(F^n(x)),\varphi(F_k^n(x))>0$ for all $n\ge1$ and $\varphi\in C^*\setminus\{0\}$, so $F$ and $F_k$ are nonsupporting. Moreover, $\norm{F-F_k}_C\le\sum_{j>k}a_j=2^{-k}\to0$ as $k\to\infty$.

(ii) Since $\norm{b}_1=\frac13$ and $2b_{j+1}=\frac12b_j\le\frac13a_j=a_j\norm{b}_1$ for all $j\ge1$, we have
\begin{equation}\label{eq:ex-Fb}
    Q(b)=\frac12b,\qquad F(b)=\frac56b.
\end{equation}
Next, set $v=\frac13a+2b$. Then $\norm{v}_1=1$ and $2v_{j+1}=\frac13a_j+b_j\le a_j$ for each $j\ge1$, which gives $Q(v)_j=2v_{j+1}=\frac13a_j+b_j$ and thus $F(v)=v$. Moreover, for every $x\in C$,
\[
    F(x)\le\norm{x}_1(a+b) \le\norm{x}_1(a+6b) =3\norm{x}_1v.
\]
Since $F$ is order-preserving and homogeneous with $F(v)=v$, it follows that
\begin{equation}\label{eq:ex-Fv-bound}
    F^n(x)\le3\norm{x}_1v,\qquad x\in C,\ n\ge1.
\end{equation}

We first show that $\sigma_C(F)\subseteq[\frac56,1]$. Suppose that $F(y)=\lambda y$ for some $y\in C\setminus\{0\}$. Since $F(y)\ge\norm{y}_1b>0$, we have $\lambda>0$ and $y\ge\lambda^{-1}\norm{y}_1b$. Since $F$ is order-preserving and homogeneous, \eqref{eq:ex-Fb} yields
\[
    \lambda^n y=F^n(y) \ge\lambda^{-1}\norm{y}_1F^n(b) =\lambda^{-1}\norm{y}_1\left(\frac56\right)^n b, \qquad n\ge1.
\]
Then $\lambda\ge\frac56$. On the other hand, \eqref{eq:ex-Fv-bound} gives $\lambda^ny=F^n(y)\le3\norm{y}_1v$ for all $n\ge1$, which implies $\lambda\le1$. Hence $\sigma_C(F)\subseteq[\frac56,1]$.

We now prove $[\frac56,1]\subseteq\sigma_C(F)$. Fix $\lambda\in[\frac56,1]$. Solving the equation $2Sx+b=\lambda x$ with $\norm{x}_1=1$ yields the sequence $x=(x_j)_{j\ge1}$ given by
\[
    x_j= \left(1-\frac\lambda2\right) \left(1-\frac{1}{3(\lambda-\frac12)}\right) \left(\frac\lambda2\right)^{j-1} +\frac{4^{-j}}{\lambda-\frac12}, \qquad j\ge1.
\]
Moreover, since $(2-\lambda)\lambda^j\le(2-\lambda)\lambda\le1$ for all $j\ge1$, we obtain
\[
    \begin{aligned}
        \frac{2x_{j+1}}{a_j} =(2-\lambda) \left(1-\frac{1}{3(\lambda-\frac12)}\right)\lambda^j +\frac{2^{-j-1}}{\lambda-\frac12}<1.
    \end{aligned}
\]
Thus $Q(x)=2Sx$ and $F(x)=2Sx+b=\lambda x$. Hence $[\frac56,1]\subseteq\sigma_C(F)$.

Combining $\sigma_C(F)\subseteq[\frac56,1]$ and $[\frac56,1]\subseteq\sigma_C(F)$ yields $\sigma_C(F)=[\frac56,1]$.

(iii) By~(ii), $F(v)=v$ gives $r_C(F)\ge1$, while \eqref{eq:ex-Fv-bound} yields $r_C(F)\le1$; hence $r_C(F)=1$. Since $b$ is a quasi-interior point in $C$ and $r_C(F)=1>\frac56$, it follows from~\eqref{eq:ex-Fb} that $F$ does not satisfy condition~\conditionref{eq:compact-increment}.

(iv) Clearly, $F_k(b)\le F(b)=\frac56b$ by~\eqref{eq:ex-Fb}, and $P_ka\le2^k b$. Consequently, for any $x\in C$,
\[
    F_k(x)\le\norm{x}_1(P_ka+b) \le(2^k+1)\norm{x}_1b.
\]
Since $F_k$ is order-preserving and homogeneous,
\[
    F_k^m(x)\le(2^k+1)\norm{x}_1 \left(\frac56\right)^{m-1}b, \qquad m\ge1.
\]
Thus $r_C(F_k)\le\frac56$ for each $k\ge1$.

Combining~(i)--(iv), we conclude that $F$ does not have a continuous cone spectral radius.
\end{proof}
\end{example}

\begin{remark}
In Example~\ref{ex:compact-nonsupport}, define $A(x):=\norm{x}_1a$ for $x\in C$. Then $r_C(2S)=2$ and $r_C(A)=1$. Since $Q(a)=a$ and $Q(x)\le A(x)$ for all $x\in C$, we have $r_C(Q)=1$. Thus, taking the lattice infimum of $2S$ and $A$ yields a compact map $Q$, reducing the cone spectral radius from $2$ to $1$.
\end{remark}

\subsection{Non-subadditive pair formation maps}\label{Non-subadditive pair formation maps}

Mating functions are widely used in two-sex population models, such as those for mosquito~\cite{BaiZhao2022,QiuWeiShanZhu2020,WangZhangZhao2026} and frog populations~\cite{SunLou2026,SunTseZhaLou2027}. Continuity with respect to mating functions in structured two-sex models was studied by Thieme~\cite{ThiemeContinuity2024}. Although standard mating laws such as the minimum and harmonic mean laws~\cite{Hadeler1988} are not subadditive, the following example shows that the associated compact maps still satisfy condition~\conditionref{eq:compact-increment}.

\begin{example}\label{ex:pairing-increment}
Let $X=C([0,1])\times C([0,1])$ and $C=X_+$. Fix $\theta\in(0,1)$, $\rho>0$, and $\gamma\in(0,\infty]$. Following Hadeler et al.~\cite[Section~4]{Hadeler1988}, define $\phi_\gamma\colon[0,\infty)^2\to[0,\infty)$ by
\[
    \phi_\gamma(a,b) =\rho\bigl(\theta a^{-\gamma} +(1-\theta)b^{-\gamma}\bigr)^{-1/\gamma}, \quad\gamma<\infty, \qquad \phi_\infty(a,b)=\rho\min\{a,b\}
\]
for $a,b>0$, and $\phi_\gamma(a,b)=0$ whenever $a=0$ or $b=0$. This family includes the following mating laws:
\begin{itemize}
    \item the harmonic mean: $\rho\frac{ab}{\theta b+(1-\theta)a}$ ($\gamma=1$);
    \item the symmetric harmonic mean: $\rho\frac{2ab}{a+b}$ ($\gamma=1$, $\theta=\frac{1}{2}$);
    \item the minimum law: $\rho\min\{a,b\}$ ($\gamma=\infty$).
\end{itemize}
Let $k_1,k_2\in C([0,1]^2)$ satisfy $k_1(s,t),k_2(s,t)>0$ for all $(s,t)\in[0,1]^2$, and define compact linear operators $T_i\colon C([0,1])\to C([0,1])$ by
\[
    T_i z(s)=\int_0^1 k_i(s,t)z(t)\,\dd t, \qquad i=1,2.
\]
Define $F_\gamma\colon C\to C$ by
\[
    F_\gamma(u,v) =\bigl(T_1(\phi_\gamma(u,v)), T_2(\phi_\gamma(u,v))\bigr).
\]
Then the following statements hold:
\begin{itemize}
    \item[\textup{(i)}] $F_\gamma$ is continuous, compact, homogeneous, and order-preserving;
    \item[\textup{(ii)}] $F_\gamma$ is not subadditive;
    \item[\textup{(iii)}] $F_\gamma$ satisfies condition~\conditionref{eq:compact-increment};
    \item[\textup{(iv)}] If $F_\gamma(u,v)=\lambda(u,v)$ for some $\lambda>0$ and $(u,v)\in C\setminus\{0\}$, then $(u,v)\in\Int{C}$.
\end{itemize}
Consequently, $F_\gamma$ has a continuous cone spectral radius.
\begin{proof}
(i) It is straightforward to verify that $F_\gamma$ is continuous, compact, homogeneous, and order-preserving, and we omit the details.

(ii) We have $F_\gamma(\mathbf1,0)=F_\gamma(0,\mathbf1)=0$, whereas $F_\gamma(\mathbf1,\mathbf1)=\rho(T_1\mathbf1,T_2\mathbf1)>0$. Thus $F_\gamma$ is not subadditive.

(iii) Let $(u,v)\in C$ be a quasi-interior point satisfying $F_\gamma(u,v)\le\lambda(u,v)$ for some $\lambda\ge0$. Then $u(s),v(s)>0$ for all $s\in[0,1]$, so $(u,v)\in\Int{C}$. Lemma~\ref{lem:interior-upper} yields $r_C(F_\gamma)\le\lambda$. Thus $F_\gamma$ satisfies condition~\conditionref{eq:compact-increment}.

(iv) Suppose that $F_\gamma(u,v)=\lambda(u,v)$ for some $\lambda>0$ and $(u,v)\in C\setminus\{0\}$. If $\phi_\gamma(u,v)\equiv0$, then $F_\gamma(u,v)=(0,0)$, contradicting $\lambda(u,v)\ne(0,0)$. Thus $\phi_\gamma(u,v)$ is a nonnegative continuous function on $[0,1]$ with $\phi_\gamma(u,v)\not\equiv0$. Since $k_i(s,t)>0$ for all $(s,t)\in[0,1]^2$, it follows that
\[
    T_i(\phi_\gamma(u,v))(s) =\int_0^1 k_i(s,t)\phi_\gamma(u(t),v(t))\,\dd t>0, \qquad s\in[0,1],\quad i=1,2.
\]
Hence $u(s)=\lambda^{-1}T_1(\phi_\gamma(u,v))(s)>0$ and $v(s)=\lambda^{-1}T_2(\phi_\gamma(u,v))(s)>0$ for all $s\in[0,1]$, so $(u,v)\in\Int{C}$ is a quasi-interior point of $C$.

Combining~\textup{(i)}, \textup{(iii)}, and~\textup{(iv)}, we deduce from Theorem~\ref{thm:compact-qi} that $F_\gamma$ has a continuous cone spectral radius.
\end{proof}
\end{example}

\subsection{A mosquito model with sex-dependent diffusion and mortality}

In this subsection, we apply Theorem~\ref{thm:zero-components} to establish continuity of the basic reproduction ratio for a variant of the mosquito model of Wang, Zhang, and Zhao~\cite{WangZhangZhao2026}. We follow their notation, except that the adult diffusion and mortality rates are sex-dependent.

\begin{example}\label{ex:mosquito-next-generation}
Let $\Omega\subset\R^n$ be a bounded connected domain with smooth boundary and outward unit normal $\nu$. Let $u_A(x,t)$, $u_M(x,t)$, and $u_F(x,t)$ denote the densities of aquatic, male, and female mosquitoes, respectively. Define the mating function $H\colon\R_+^2\to\R_+$ by
\[
    H(a,b)=
    \begin{cases}
        \dfrac{ab}{a+b},&(a,b)\ne(0,0),\\[4pt]
        0,&(a,b)=(0,0).
    \end{cases}
\]
We consider the following system:
\begin{equation}\label{eq:mosquito-model}
    \begin{cases}
        \displaystyle \frac{\partial u_A}{\partial t} =\rho(x,t)H(u_M,u_F)\left(1-\frac{u_A}{K(x,t)}\right)\\[4pt]
        \phantom{\displaystyle\frac{\partial u_A}{\partial t}={}} -d_A(x,t)u_A-\gamma(x,t)u_A, &x\in\Omega,\ t>0,\\[6pt]
        \displaystyle \frac{\partial u_M}{\partial t} =D_M\Delta u_M+\theta\gamma(x,t)u_A-d_M(x,t)u_M, &x\in\Omega,\ t>0,\\[6pt]
        \displaystyle \frac{\partial u_F}{\partial t} =D_F\Delta u_F+(1-\theta)\gamma(x,t)u_A-d_F(x,t)u_F, &x\in\Omega,\ t>0,\\[6pt]
        \displaystyle \frac{\partial u_M(x,t)}{\partial\nu}=0,\quad \frac{\partial u_F(x,t)}{\partial\nu}=0, &x\in\partial\Omega,\ t>0.
    \end{cases}
\end{equation}
Here $\rho(x,t)$ is the reproductive rate, $K(x,t)$ is the carrying capacity of aquatic mosquitoes, and $\gamma(x,t)$ is the maturation rate. The functions $d_A(x,t)$, $d_M(x,t)$, and $d_F(x,t)$ are the mortality rates of aquatic, male, and female mosquitoes, respectively. The constants $D_M$ and $D_F$ are the diffusion rates of male and female mosquitoes, respectively, and $\theta$ is the probability that an aquatic mosquito matures into a male.

Following~\cite{WangZhangZhao2026}, we impose the following assumption:
\begin{itemize}
    \item[\textnormal{\bfseries(H1)}] $D_M,D_F>0$, $\theta\in(0,1)$, $T>0$, and $\kappa\in(0,1)$ are constants, and $\rho,K,d_A,d_M,d_F,\gamma\in C^{\kappa,\kappa/2}(\overline\Omega\times\R)$ are strictly positive and $T$-periodic in $t$.
\end{itemize}

Set
\[
    X=C(\overline\Omega,\R^3),\qquad P=C(\overline\Omega,\R_+^3),\qquad \mathbb X=C_T(\R,X),\qquad \mathbb P=C_T(\R,P),
\]
where $C_T(\R,X)$ denotes the space of continuous $T$-periodic functions from $\R$ to $X$, equipped with the norm
\[
    \norm{v}=\max_{N\in\{A,M,F\}} \max_{(x,t)\in\overline\Omega\times[0,T]}|v_N(x,t)|, \qquad v=(v_A,v_M,v_F)\in\mathbb X.
\]

Let $\{\Phi(t,s):t\ge s\}$ be the evolution family of the linear system in~\cite[Section~3.2]{WangZhangZhao2026}, with the sex-dependent diffusion and mortality rates specified above. For $w=(w_A,w_M,w_F)\in P$, set
\[
    F(t)w=\bigl(\rho(\cdot,t)H(w_M,w_F),0,0\bigr).
\]
Following~\cite[Section~3.2]{WangZhangZhao2026}, we define the next-generation operator $\mathcal L \colon\mathbb P\to\mathbb P$ by
\begin{equation}\label{eq:mosquito-next-generation}
    [\mathcal L v](t)=\int_0^\infty\Phi(t,t-s)F(t-s)v(t-s)\,\dd s, \qquad v\in\mathbb P,
\end{equation}
and the basic reproduction ratio by
\begin{equation}\label{eq:mosquito-R0-definition}
    \mathcal R_0:=r_{\mathbb P}(\mathcal L).
\end{equation}

Then the following statements hold:
\begin{itemize}
    \item[\textup{(i)}] $\mathcal L^2\colon\mathbb P\to\mathbb P$ is continuous, compact, homogeneous, and order-preserving;
    \item[\textup{(ii)}] $\mathcal L^2$ is not subadditive, but satisfies condition~\conditionref{eq:compact-increment-prime};
    \item[\textup{(iii)}] for each $\lambda\in\sigma_{\mathbb P}(\mathcal L^2)\cap(0,\infty)$, there exists $v\in\mathbb P\setminus\{0\}$ with $\mathcal L^2v=\lambda v$ such that each nonzero component of $v$ is a quasi-interior point of the corresponding component cone.
    \item[\textup{(iv)}] $\mathcal R_0=r_{\mathbb P}(\mathcal L)=\sqrt{r_{\mathbb P}(\mathcal L^2)}$.
\end{itemize}
Consequently, $\mathcal L$ has a continuous cone spectral radius, and hence the basic reproduction ratio $\mathcal R_0$ is continuous.

\begin{proof}
(i) As in~\cite[Section~3.2]{WangZhangZhao2026}, the evolution family $\Phi$ is exponentially stable, so there exist constants $M\ge1$ and $\delta>0$ such that
\[
    \norm{\Phi(t,s)w}_X \le M\e^{-\delta(t-s)}\norm{w}_X, \qquad w\in X,\quad t\ge s.
\]
Since $H$ is homogeneous, nondecreasing in each variable, and globally Lipschitz continuous, $\mathcal L$ is well defined, bounded, homogeneous, and order-preserving, and satisfies
\begin{equation}\label{eq:mosquito-L-Lipschitz}
    \norm{\mathcal Lu-\mathcal Lv} \le L\norm{u-v}, \qquad u,v\in\mathbb P,
\end{equation}
for some constant $L>0$. Consequently, $\mathcal L^2$ is continuous, homogeneous, and order-preserving.

We next prove compactness of $\mathcal L^2$ in two steps.

\textbf{Step 1.} Introduce the scalar solution operators.

For $g\in C_T(\R,C(\overline\Omega,\R))$, let $\mathcal R_Ag$ be the unique $T$-periodic solution of $\partial_t w+(d_A+\gamma)w=g$, given by
\begin{equation}\label{eq:mosquito-aquatic-resolvent}
    [\mathcal R_Ag](x,t) =\int_0^\infty \exp\!\left( -\int_{t-s}^t \bigl(d_A(x,\tau)+\gamma(x,\tau)\bigr)\,\dd\tau \right)g(x,t-s)\,\dd s.
\end{equation}
For $N=M,F$, let $\mathcal R_Ng$ be the unique $T$-periodic solution of
\begin{equation}\label{eq:mosquito-adult-resolvent}
    \begin{cases}
        \partial_t w-D_N\Delta w+d_N(x,t)w=g(x,t), &x\in\Omega,\ t\in\R,\\
        \partial_\nu w=0, &x\in\partial\Omega,\ t\in\R.
    \end{cases}
\end{equation}
The maximum principle implies that $\mathcal R_A,\mathcal R_M,\mathcal R_F$ are bounded. For $p>n+2$, the parabolic $L^p$ estimates (see, e.g.,~\cite[Chapter~IV]{LSU1968}) give
\[
    \norm{\mathcal R_Ng}_{W_p^{2,1}(\Omega\times(0,T))} \le C_p\norm{g}, \qquad N=M,F,
\]
where $C_p$ is independent of $g$. The compact embedding $W_p^{2,1}(\Omega\times(0,T)) \hookrightarrow C(\overline\Omega\times[0,T])$ therefore implies that $\mathcal R_M$ and $\mathcal R_F$ are compact. Moreover, by the strong maximum principle and time periodicity (see e.g., \cite[Chapter~7]{Smith1995}), if $g\ge0$ and $g\not\equiv0$, then
\begin{equation}\label{eq:mosquito-adult-positivity}
    [\mathcal R_Ng](x,t)>0, \qquad (x,t)\in\overline\Omega\times\R,\quad N=M,F.
\end{equation}

The variation-of-constants formula and the definitions of $\mathcal R_A,\mathcal R_M,\mathcal R_F$ yield
\begin{equation}\label{eq:mosquito-L-components}
    \begin{aligned}
        (\mathcal Lv)_A &=\mathcal R_A[\rho H(v_M,v_F)],\\
        (\mathcal Lv)_M &=\theta\mathcal R_M[\gamma(\mathcal Lv)_A],\\
        (\mathcal Lv)_F &=(1-\theta)\mathcal R_F[\gamma(\mathcal Lv)_A].
    \end{aligned}
\end{equation}

\textbf{Step 2.} Prove compactness of $\mathcal L^2$.

Consider any bounded sequence $(v_j)_{j\ge1}$ in $\mathbb P$. In view of~\eqref{eq:mosquito-L-components}, boundedness of $\mathcal L$ and compactness of $\mathcal R_M,\mathcal R_F$ imply that $((\mathcal Lv_j)_M,(\mathcal Lv_j)_F)$ is relatively compact. Applying the same formulas to $\mathcal Lv_j$ and using continuity of $H$ and $\mathcal R_A,\mathcal R_M,\mathcal R_F$, we obtain relative compactness of $(\mathcal L^2v_j)$ in $\mathbb X$. Hence $\mathcal L^2$ is compact.

(ii) We first verify condition~\conditionref{eq:compact-increment-prime}. Let $\mathbf1=(1,1,1)$. From~\eqref{eq:mosquito-L-Lipschitz}, we have
\[
    \norm{\mathcal L^2(u+v)-\mathcal L^2u} \le L^2\norm{v}, \qquad u,v\in\mathbb P.
\]
Since $\mathcal L^2$ is order-preserving,
\[
    0\le\mathcal L^2(u+v)-\mathcal L^2u \le L^2\norm{v}\mathbf1.
\]
Define $\mathcal H\colon\mathbb P\to\mathbb P$ by
\[
    \mathcal H(v)=L^2\norm{v}\mathbf1.
\]
This map is continuous, compact, and homogeneous, so condition~\conditionref{eq:compact-increment-prime} holds.

To prove that $\mathcal L^2$ is not subadditive, take $v=(0,1,0)$ and $w=(0,0,1)$. Clearly, $\mathcal Lv=\mathcal Lw=0$, whereas
\[
    (\mathcal L(v+w))_A=\mathcal R_A[\rho/2]>0.
\]
Combining~\eqref{eq:mosquito-L-components} and~\eqref{eq:mosquito-adult-positivity} gives $(\mathcal L(v+w))_M>0$ and $(\mathcal L(v+w))_F>0$. Consequently,
\[
    (\mathcal L^2(v+w))_A =\mathcal R_A\bigl[ \rho H((\mathcal L(v+w))_M, (\mathcal L(v+w))_F) \bigr]>0.
\]
Hence $\mathcal L^2(v+w)\nleq\mathcal L^2v+\mathcal L^2w$, so $\mathcal L^2$ is not subadditive.

(iii) Fix $\lambda\in\sigma_{\mathbb P}(\mathcal L^2)\cap(0,\infty)$ and choose $v\in\mathbb P\setminus\{0\}$ with $\mathcal L^2v=\lambda v$. Since $\mathcal L^2v\ne0$, \eqref{eq:mosquito-L-components} implies that $(\mathcal Lv)_A\not\equiv0$. It follows from~\eqref{eq:mosquito-adult-positivity} that $(\mathcal Lv)_M>0$ and $(\mathcal Lv)_F>0$. Consequently, \eqref{eq:mosquito-aquatic-resolvent} gives
\[
    (\mathcal L^2v)_A =\mathcal R_A\bigl[ \rho H((\mathcal Lv)_M,(\mathcal Lv)_F) \bigr]>0.
\]
Applying~\eqref{eq:mosquito-adult-positivity} once more gives $(\mathcal L^2v)_M>0$ and $(\mathcal L^2v)_F>0$. Since $v=\lambda^{-1}\mathcal L^2v$, we have $v_N>0$ on $\overline\Omega\times[0,T]$ for each $N\in\{A,M,F\}$, and hence each $v_N$ is a quasi-interior point of $C_T(\R,C(\overline\Omega,\R_+))$.

(iv) Since $\mathcal L^2$ is compact by~\textup{(i)}, \eqref{eq:bonsall-radius} gives
\[
    r_{\mathbb P}(\mathcal L^2) =\widetilde r_{\mathbb P}(\mathcal L^2) =\lim_{n\to\infty}\norm{\mathcal L^{2n}}_{\mathbb P}^{1/n} =\widetilde r_{\mathbb P}(\mathcal L)^2 =r_{\mathbb P}(\mathcal L)^2.
\]
Let $\mathcal L_k\colon\mathbb P\to\mathbb P$ be the next-generation operators associated with perturbations of system~\eqref{eq:mosquito-model} satisfying \textup{(H1)}, and suppose $\norm{\mathcal L_k-\mathcal L}_{\mathbb P}\to0$. In view of~\eqref{eq:mosquito-L-Lipschitz},
\[
    \norm{\mathcal L_k^2-\mathcal L^2}_{\mathbb P} \le \bigl(\norm{\mathcal L_k}_{\mathbb P}+L\bigr) \norm{\mathcal L_k-\mathcal L}_{\mathbb P} \to0.
\]
Since each $\mathcal L_k^2$ is compact as shown in \textup{(i)}, Theorem~\ref{thm:zero-components} gives $r_{\mathbb P}(\mathcal L_k^2)\to r_{\mathbb P}(\mathcal L^2)$. It follows that $r_{\mathbb P}(\mathcal L_k)\to r_{\mathbb P}(\mathcal L)$, which establishes continuity of $\mathcal R_0$.
\end{proof}
\end{example}

\noindent
{\bf Acknowledgments.} 
Lei Zhang was supported by the National Natural Science Foundation of China (12471168, 12471464), the Natural Science Basic Research Program of Shaanxi (2026JC-YXQN-015), and the Fundamental Research Funds for the Central Universities (GK202602001)
\\
\noindent
{\bf Declaration of AI Assistance.} The research problem and the initial idea of extending existing results from the interior to the relative interior originated with the human authors. Building on this idea, AI generated the constructive proof resolving the open problem and a key counterexample. All AI-generated arguments, constructions, and text were thoroughly verified, refined, and approved by the authors, who take full responsibility for the entire content of this paper.


\begin{thebibliography}{99}
    \small
    \hypersetup{urlcolor=black}

\bibitem{AbramovichAliprantis2002}
Y.~A. Abramovich and C.~D. Aliprantis, {\it An invitation to operator theory}, Graduate Studies in Mathematics, 50, Amer. Math. Soc., Providence, RI, 2002.

\bibitem{AO2017}
A.~V. Arutyunov and V.~V. Obukhovskii, {\it Convex and set-valued analysis}, De Gruyter Graduate, De Gruyter, Berlin, 2017.

\bibitem{BaiZhao2022}
Z. Bai and X.-Q. Zhao, Threshold dynamics of a nonlocal and time-delayed West Nile virus model with seasonality, Commun. Nonlinear Sci. Numer. Simul. {\bf 115} (2022), Paper No. 106758, 19 pp.

\bibitem{Bonsall1958}
F.~F. Bonsall, Linear operators in complete positive cones, Proc. London Math. Soc. (3) {\bf 8} (1958), 53--75.

\bibitem{Drnovsek2000}
R. Drnov\v sek, Bounds for the spectral radius of positive operators, Comment. Math. Univ. Carolin. {\bf 41} (2000), no.~3, 459--467.

\bibitem{Gripenberg2015}
G. Gripenberg, On the definition of the cone spectral radius, Proc. Amer. Math. Soc. {\bf 143} (2015), no.~4, 1617--1625.

\bibitem{Hadeler1988}
K.-P. Hadeler, R. Waldst\"atter and A. W\"orz-Busekros, Models for pair formation in bisexual populations, J. Math. Biol. {\bf 26} (1988), no.~6, 635--649.

\bibitem{LSU1968}
O.~A. Ladyzhenskaya, V.~A. Solonnikov and N.~N. Ural\cprime tseva, {\it [Linear and quasi-linear equations of parabolic type]} (Russian), Izdat. ``Nauka'', Moscow, 1967.

\bibitem{LNbook}
B. Lemmens and R.~D. Nussbaum, {\it Nonlinear Perron-Frobenius theory}, Cambridge Tracts in Mathematics, 189, Cambridge Univ. Press, Cambridge, 2012.

\bibitem{LN}
B. Lemmens and R.~D. Nussbaum, Continuity of the cone spectral radius, Proc. Amer. Math. Soc. {\bf 141} (2013), no.~8, 2741--2754.

\bibitem{MPN2002}
J. Mallet-Paret and R.~D. Nussbaum, Eigenvalues for a class of homogeneous cone maps arising from max-plus operators, Discrete Contin. Dyn. Syst. {\bf 8} (2002), no.~3, 519--562.

\bibitem{MPN2010}
J. Mallet-Paret and R.~D. Nussbaum, Generalizing the Krein-Rutman theorem, measures of noncompactness and the fixed point index, J. Fixed Point Theory Appl. {\bf 7} (2010), no.~1, 103--143.

\bibitem{Nussbaum1981}
R.~D. Nussbaum, Eigenvectors of nonlinear positive operators and the linear Kre\u in-Rutman theorem, in {\it Fixed point theory (Sherbrooke, Que., 1980)}, pp. 309--330, Lecture Notes in Math., 886, Springer, Berlin, 1981.

\bibitem{Nussbaum1986}
R.~D. Nussbaum, Convexity and log convexity for the spectral radius, Linear Algebra Appl. {\bf 73} (1986), 59--122.

\bibitem{Peperko2018}
A. Peperko, Uniform boundedness principle for nonlinear operators on cones of functions, J. Funct. Spaces {\bf 2018}, Art. ID 6783748, 5 pp.

\bibitem{QiuWeiShanZhu2020}
Z.~P. Qiu et al., Monotone dynamics and global behaviors of a West Nile virus model with mosquito demographics, J. Math. Biol. {\bf 80} (2020), no.~3, 809--834.

\bibitem{Rudin1976}
W. Rudin, {\it Principles of mathematical analysis}, third edition, International Series in Pure and Applied Mathematics, McGraw-Hill, New York-Auckland-D\"usseldorf, 1976.

\bibitem{Sawashima1964}
I. Sawashima, On spectral properties of some positive operators, Natur. Sci. Rep. Ochanomizu Univ. {\bf 15} (1964), 53--64.

\bibitem{Schaefer1974}
H.~H. Schaefer, {\it Banach lattices and positive operators}, Die Grundlehren der mathematischen Wissenschaften, Band 215, Springer, New York-Heidelberg, 1974.

\bibitem{Smith1995}
H.~L. Smith, {\it Monotone dynamical systems}, Mathematical Surveys and Monographs, 41, Amer. Math. Soc., Providence, RI, 1995.

\bibitem{SunLou2026}
B. Sun and Y. Lou, A seasonal succession model for frog population dynamics with mating behaviors, J. Math. Biol. {\bf 92} (2026), no.~1, Paper No. 22, 34 pp.

\bibitem{SunTseZhaLou2027}
B. Sun et al., Threshold dynamics of a reaction-diffusion population model with seasonal succession, periodic delays and mating behaviors, Nonlinear Anal. Real World Appl. {\bf 94} (2027), Paper No. 104723, 21 pp.

\bibitem{ThiemeContinuity2024}
H.~R. Thieme, Continuity of the spectral radius, applied to structured semelparous two-sex population models, J. Difference Equ. Appl. {\bf 30} (2024), no.~8, 967--1001.

\bibitem{Thieme2024}
H.~R. Thieme, {\it Discrete-time dynamics of structured populations and homogeneous order-preserving operators}, Mathematical Surveys and Monographs, 281, Amer. Math. Soc., Providence, RI, 2024.

\bibitem{WangZhangZhao2026}
F.-B. Wang, L. Zhang, and X.-Q. Zhao, Spatial dynamics of a partially degenerate reaction-diffusion system with pair formation, Canad. J. Math. (2026), pp. 1--28.

\end{thebibliography}
\end{document}